\documentclass[12pt]{article}

\usepackage{epsfig}
\usepackage{amsfonts}
\usepackage{enumitem}
\usepackage{amsmath}
\usepackage{bbm}
\usepackage{amsthm}

\begin{document}
\newtheorem{theorem}{Theorem}[section]
\newtheorem{lemma}[theorem]{Lemma}
\newtheorem{corollary}[theorem]{Corollary}
\newtheorem{proposition}[theorem]{Proposition}
\newtheorem{observation}[theorem]{Observation}
\newtheorem{definition}[theorem]{Definition}
\newtheorem{claim}{Claim}
\newtheorem{conjecture}[theorem]{Conjecture}
\newtheorem{problem}[theorem]{Problem}

\title{A note on Gomory-Hu trees}

\author{Matt DeVos  \and 
  Danielle Rogers \and 
  Alexandra Wesolek\thanks{
Supported by the Vanier Canada Graduate Scholarships program
while this research was conducted.
Present address: LaBRI, CNRS, University of Bordeaux,
Talence, France.
Email: \texttt{alexandrawesolek@gmail.com}.}\\\\
  {Department of Mathematics}\\
  {Simon Fraser University}\\
  {Burnaby, B.C. V5A 1S6} \\
  {Canada}\\
    \phantom{email: {\tt \{mdevos, danielle\_rogers, agwesole\}@sfu.ca}}
}

\date{}

\maketitle

\begin{abstract}
In 1961 Gomory and Hu published a famous algorithm that receives as input a graph $G = (V,E)$ with a weight function $w : E \rightarrow {\mathbb R}_{\geq 0}$ and outputs a labelled tree $T$ with vertex set~$V$ that explicitly determines for every pair of vertices $u,v \in V$ a minimum weight edge-cut of $G$ separating $u$ and $v$.  The purpose of this note is to use uncrossed minimum cut bases to give a simple alternate correctness proof, together with a non-algorithmic proof of the existence of this tree $T$.  

\end{abstract}

\section{Introduction}

Throughout we assume that graphs are finite, loopless and without parallel edges.  A \emph{weighted} graph consists of a graph $G = (V,E)$ together with a weight function $w : E \rightarrow {\mathbb R}$.  For a set $S \subseteq E$ we define $w(S) = \sum_{e \in S} w(e)$.  For a set $X \subseteq V$ we define $\delta_G(X) = \{ xy \in E \mid \mbox{$x \in X$ and $y \not\in X$} \}$ and we call any set of this form a \emph{cut} (we will drop the subscript $G$ if the graph is clear from context).  For sets $A,B$ we denote the symmetric difference by $A \oplus B = (A \setminus B) \cup (B \setminus A)$ and we observe that $\delta(X) \oplus \delta(Y) = \delta(X \oplus Y)$.  Assume now that $G$ is a connected graph.  In this case $\delta(X) = \delta(Y)$ implies that $\delta(X \oplus Y) = \emptyset$, so either $Y = X$ or $Y = V \setminus X$.  
So, for connected graphs nonempty cuts correspond to partitions of the vertex set with two blocks.  For $u,v \in V$ we say that a cut $C$ \emph{separates} $u$ and $v$ if $C = \delta(X)$ and $| \{u,v\} \cap X| = 1$.  

In 1956 Ford and Fulkerson \cite{ford1956maximal} established a beautiful theorem equating the maximum flow in a directed graph between a pair of vertices, and the capacity of the minimum cut separating them.  One consequence of their work is a method to find a minimum weight cut separating a given pair of vertices.  The work of Gomory and Hu \cite{gomory1961multi} builds upon this; they operate in the setting of (undirected) graphs and construct a structure that encodes a minimum weight cut separating $u$ and $v$ for every pair of vertices $u,v$.  To describe this structure we require another definition.  If $T$ is a tree with vertex set $V$, then for every edge $e \in E(T)$ the graph $T - e$ has two components, $T_1, T_2$ and we call $\{ V(T_1), V(T_2) \}$ the \emph{fundamental partition} of $V(T)$ \emph{associated with} $e,T$.

\begin{theorem}[Gomory-Hu]
\label{gomory-hu}
For every connected weighted graph $G=(V,E)$, there exists a tree $T = (V, \{f_1, \ldots, f_k \} )$ so that setting $\{ X_i, V \setminus X_i \}$ to be the fundamental partition of $V$ associated with $f_i,T$, the following holds:  For every pair of distinct vertices $u,v \in V$ there exists $1 \le i \le k$ so that $\delta_G(X_i)$ is a minimum weight cut (of $G$) separating $u$ and $v$.
\end{theorem}

In fact, Gomory and Hu provide an algorithm that produces such a tree $T$, and the theorem follows from the correctness of this algorithm.   The key ingredient in the proof is the submodularity of edge-cuts in a graph.  Let $G = (V,E)$ be a connected graph with weight function $w : E \rightarrow {\mathbb R}$ then for every $X \subseteq V$ we define $w(X) = w( \delta(X))$.  For a non-negative weight function $w$ and every $X,Y \subseteq V$ the following holds:

\begin{equation}
\label{submodular}
w(X \cap Y) + w(X \cup Y) \le w(X) + w(Y) 
\end{equation}

We say that the cuts $\delta(X)$ and $\delta(Y)$ \emph{cross} if all four of the sets $X \cap Y$, $X \setminus Y$, $Y \setminus X$, and $V \setminus (X \cup Y)$ are nonempty, and otherwise we say they are \emph{uncrossed}.  More generally, we say that a collection of cuts ${\mathcal C}$ is \emph{uncrossed} if the cuts in ${\mathcal C}$ are pairwise uncrossed.  By careful application of the above submodular inequality, one may show that a Gomory-Hu tree can be constructed in a greedy manner.  Namely, we choose two vertices $x,y$ and a minimum cut $C$ separating them.  We can assume this is the cut associated with some edge of the tree, so we may now restrict attention to cuts that do not cross $C$, and proceed to find another minimum cut separating a pair of vertices, and so on.  In the original this assumption is enforced by operating on graphs obtained from the original by identifying subsets of vertices.  Later Gusfield \cite{gusfield1990very} developed a variation of this approach which finds cuts in the original and then applies the submodular inequality to adjust them.  The procedure we present here is a further variation of this that does not improve on running time, but incorporates a bit of linear algebra to give an alternate proof of correctness.  

\bigskip

We define the \emph{binary} incidence matrix of a graph $G = (V,E) = ( \{v_1, \ldots, v_n\}, \{e_1, \ldots, e_m\} )$ to be the $m \times n$ matrix $Q$ over the field of order 2, denoted ${\mathbb F}_2$ given by the rule that the $(i,j)$ entry of $Q$ is a 1 if $e_i$ is incident with $v_j$ and is otherwise 0.  For any subset of vertices $X$ (edges $S$) we let ${\mathbf 1}_X \in {\mathbb F}_2^n$  $({\mathbf 1}_S \in {\mathbb F}_2^m)$ denote the \emph{indicator} vector of $X$ $(S)$ (i.e. ${\mathbf 1}_X$ has a 1 in position $i$ if $v_i \in X$ and otherwise this entry is 0).  Note that $Q {\mathbf 1}_X = {\mathbf 1}_{\delta(X)}$ so assuming $G$ is connected, the nullspace of $Q$ is $\{ 0, {\mathbf 1}_V \}$ and the cocycle space has dimension $n-1$.  We define a collection ${\mathcal C} = \{C_1, \ldots, C_{n-1} \}$ to be a \emph{cut basis} if $\{ {\mathbf 1}_{C_1}, \ldots, {\mathbf 1}_{C_{n-1}} \}$ is a basis of the cocycle space (note that this is equivalent to the condition that for every cut $D$ there exists a unique subset ${\mathcal C'} \subseteq {\mathcal C}$ so that $\oplus_{C \in {\mathcal C'}} C = D$).  If $G$ is equipped with a weight function $w : E \rightarrow {\mathbb R}$, we call ${\mathcal C}$ a \emph{min cut basis} if $\sum_{i=1}^{n-1} w(C_i)$ is minimum over all cut bases. The following theorem, established by de Pina \cite{coelho1995applications} for nonnegative edge weights, gives the key equivalence allowing us to work with minimum cut bases. We observe that the equivalence holds for arbitrary real edge weights.

\begin{theorem}
\label{ghmceq}
Let $G = (V,E)$ be a connected graph with $|V| = n$, let $w : E \rightarrow {\mathbb R}$ and let $X_1, \ldots, X_{n-1} \subseteq V$.  The following are equivalent: 

\begin{enumerate}

\item There exists a Gomory-Hu tree for which the set of associated fundamental partitions is $\{ \{ X_1, V \setminus X_1\}, \ldots, \{ X_{n-1}, V \setminus X_{n-1} \} \}$

\item $\{ \delta(X_1), \ldots, \delta(X_{n-1}) \}$ is an uncrossed minimum cut basis.

\end{enumerate}
\end{theorem}

In contrast to the result of De Pina, we work only with bases and show how to uncross them. Later in this introduction we will introduce an explicit algorithm that will permit us to compute a Gomory-Hu tree from an uncrossed min cut basis.  First we give our algorithm for computing an uncrossed basis of minimum weight.  Using these two algorithms in conjunction gives a very simple process for computing a Gomory-Hu tree.

\bigskip

\fbox{\begin{minipage}{37em}
\begin{center}
{\bf Uncrossed min cut basis algorithm}
\end{center}

\underline{Input:} A connected graph $G = (V,E)$ with $|V|=n$ together with $w : E \rightarrow {\mathbb R}^{+}$.  

\bigskip

\underline{Output:} An uncrossed min cut basis.

\bigskip

${\mathcal C} := \emptyset$. \\
For $k=1$ to $n-1$ do: \\
$\mbox{\quad\quad}$ Choose vertices $x_k$ and $y_k$ not separated by any cut in ${\mathcal C}$. \\
$\mbox{\quad\quad}$ Choose a minimum cut $C_k$ separating $x_k$ and $y_k$. \\
$\mbox{\quad\quad}$ For $i=1$ to $k-1$ do: \\
$\mbox{\quad\quad\quad\quad}$ If $C_k$ crosses $C_i$, then:\\
$\mbox{\quad\quad\quad\quad\quad\quad}$ Choose $X \subseteq V$ so that $\delta(X) = C_i$ and $x_k, y_k \in X$.  \\
$\mbox{\quad\quad\quad\quad\quad\quad}$ Choose $Y \subseteq V$ so that $\delta(Y) = C_k$ and $x_i, y_i \not\subseteq X \cup Y$.\\
$\mbox{\quad\quad\quad\quad\quad\quad}$ $C_k := \delta(X \cap Y)$.\\ 
$\mbox{\quad\quad}$ ${\mathcal C} := {\mathcal C} \cup \{ C_k \} $. \\
Output ${\mathcal C}$.
\end{minipage}}

\bigskip

It is very straightforward to verify (as we shall do in the following section) that the above algorithm maintains the property that ${\mathcal C}$ is a collection of uncrossed cuts, and that $C_k$ is a minimum cut separating $x_k$ and $y_k$.  Since $C_1, \ldots, C_{k-1}$ do not separate $x_k$ and $y_k$, the vector ${\mathbf 1}_{C_k}$ is not in the span of ${\mathbf 1}_{C_1}, \ldots, {\mathbf 1}_{C_{k-1}}$, and it follows immediately from this that the output is indeed an uncrossed cut basis.  To prove that the basis output by the above algorithm is minimum, we require a result on minimum weight bases in vector spaces.  This is a thoroughly explored classical topic.  Most famously, in 1956, Kruskal \cite{kruskal1956shortest} proved that the natural greedy algorithm constructs a minimum weight spanning tree in a connected weighted graph. There are numerous variations of Kruskal's algorithm, and it also generalizes naturally to other settings, notably to vector spaces and matroids.  For our purposes, we require the correctness of the following algorithm that gives a generalization of the usual version of Kruskal on vector spaces.  Let us note that this too generalizes to matroids, but we have omitted this further extension for the sake of accessibility.  

\bigskip

\fbox{\begin{minipage}{37em}
\begin{center}
{\bf Minimum weight basis algorithm}
\end{center}

\underline{Input:} A vector space $U$, a finite set $E \subseteq U$ with ${\mathrm{span}}(E) = U$ and $w : E \rightarrow {\mathbb R}$.

\bigskip

\underline{Output:} A basis of minimum weight.

\bigskip

$B := \emptyset$.  \\
While ${\mathrm{span}}(B) \neq U$ do: \\
$\mbox{\quad\quad}$ Let $W$ be a proper subspace of $U$ with $B \subseteq W$.  \\
$\mbox{\quad\quad}$ Choose $x \in E \setminus W$ of minimum weight. \\
$\mbox{\quad\quad}$ $B:= B \cup \{x\}$. \\
Output $B$. 
\end{minipage}}

\bigskip

Finally, we address the issue of going from an uncrossed cut basis to a tree.  This is a standard procedure that we address in the third section.  For now let us indicate a simple lemma that provides the definition we use in our algorithm.  

\begin{lemma}
\label{roots}
Let $G = (V,E)$ be a connected graph and let ${\mathcal C}$ be an uncrossed cut basis.  For every $X \subset V$ with $\delta(X) \in {\mathcal C}$ there is a unique vertex $x \in X$ called the \emph{root of} $X$ for which there does not exist $X' \subset X$ with $x \in X'$ and $\delta(X') \in {\mathcal C}$.
\end{lemma}

\bigskip

\fbox{\begin{minipage}{37em}
\begin{center}
{\bf Uncrossed min cut basis $\rightarrow$ Gomory-Hu tree}
\end{center}

\underline{Input:} A connected weighted graph $G$ and an uncrossed min cut basis $\{C_1, \ldots, C_{n-1} \}$ 

\bigskip

\underline{Output:} A Gomory-Hu tree 

\bigskip

For $i=1$ to $n-1$ do: \\
$\mbox{\quad\quad}$ Let $\{X_i,Y_i\}$ be the partition of $V(G)$ with $\delta(X_i) = \delta(Y_i) = C_i$ \\
$\mbox{\quad\quad}$ Let $x_i$ be the root of $X_i$ \\
$\mbox{\quad\quad}$ Let $y_i$ be the root of $Y_i$ \\
Output $(V(G), \{ x_1 y_1, \ldots, x_{n-1} y_{n-1}\} )$
\end{minipage}}
\\
\ \\
\noindent An earlier version of this work appeared in the master's thesis of the second author \cite{Rogers2023}. Subsequently, Domschke et al. \cite{Domschke2026} characterized the individual cuts belonging to a minimum cut basis. Our results concern the simultaneous occurrence of an uncrossed family of cuts in such a basis.

\section{Min cut basis algorithm}

In this section we prove that the min weight basis algorithm and min cut basis algorithms are correct (i.e. these algorithms give the claimed output).

\begin{theorem}
\label{mwbac}
The minimum weight basis algorithm is correct.  
\end{theorem}

\begin{proof}
It follows immediately from the algorithm that the set $B$ is a linearly independent set of vectors at every step.  It follows from this that the algorithm returns a basis.  Suppose that the algorithm selects the elements in the order $x_1, \ldots, x_n$.  Choose a minimum weight basis $B^{\star} = \{y_1, \ldots, y_n\}$ so that $B^{\star}$ contains $\{x_1, \ldots,  x_k \}$ and subject to this $k$ is maximum.  If $k=n$ then $B$ is a minimum basis and we are done.  Accordingly, we now assume $k < n$ and that $x_{k+1} \not\in B^{\star}$ and we will derive a contradiction.  Let $W$ be the subspace containing $\{x_1, \ldots, x_k\}$ used in the algorithm to select $x_{k+1}$.  Since $B^{\star}$ is a basis we may express $x_{k+1}$ as a linear combination of elements in $B^{\star}$, say $x_{k+1} = \sum_{i=1}^n c_i y_i$.  Now let $C = \{ y_i \in B^{\star} \mid c_i \neq 0 \}$.  Since $C$ spans $x_{k+1}$, there exists $1 \le j \le n$ so that $y_j \in C$ and $y_j \not\in W$.  Note that the choice of $x_{k+1}$ implies that $w(x_{k+1}) \le w( y_j)$.  However, we now have a basis $(B^{\star} \setminus \{y_j\}) \cup \{x_{k+1} \}$ that contradicts the choice of $B^{\star}$.
\end{proof}

\begin{lemma}
\label{key}
For $k=1, \ldots, n-1$ the vertices $x_k, y_k$ and the final cut $C_k$ selected by the uncrossed min cut basis algorithm satisfy:
\begin{itemize}
\item $x_k$ and $y_k$ are not separated by $C_1, \ldots, C_{k-1}$
\item $C_k$ is a min cut separating $x_k$ and $y_k$.
\item $\{ C_1, \ldots C_{k} \}$ is uncrossed.
\end{itemize}
\end{lemma}

\begin{proof}
We prove this by induction on $k$ with the base case $k=1$ holding by inspection.  For the inductive step we have $k > 1$ and we may assume that $\{ C_1, \ldots C_{k-1} \}$ is uncrossed and that $C_i$ is a min cut separating $x_i$ and $y_i$ for $1 \le i \le k-1$.  Since $C_1, \ldots, C_{k-1}$ do not cross, we may indeed choose a pair of vertices $x_k, y_k$ not separated by any of these cuts (as required).  When $C_k$ is first defined it is a min cut separating $x_k$ and $y_k$ by definition.  
We claim that for $0 \le j \le k-1$ that after step $j$ of the inner for loop that
\begin{itemize}
\item $C_k$ is a min cut separating $x_k$ and $y_k$.
\item $C_k$ does not cross $C_1, \ldots C_j$.  
\end{itemize}
We prove this claim by induction on $j$ with the base $j=0$ holding trivially.  For the inductive step $j \ge 1$ and we have nothing to do if $C_k$ does not cross $C_j$, so we consider the case that $C_k$ crosses $C_j$. Since $x_k$ and $y_k$ are not separated by $C_j$, we may indeed choose $X$ so that $\delta(X) = C_j$ and $x_k, y_k \in X$ (as required).  Since $C_j$ separates $x_j$ and $y_j$ we may assume (by possibly switching $x_j$ and $y_j$) that $x_j \in X$ and $y_j \not\in X$.  Now we may choose $Y \subseteq V$ with $\delta(Y) = C_k$ so that $y_j \not\in Y$ and this gives $y_j \not\in X \cup Y$ (as required).  By possibly switching $x_k$ and $y_k$ we may assume the following figure.

\begin{center}
\includegraphics[height=4cm]{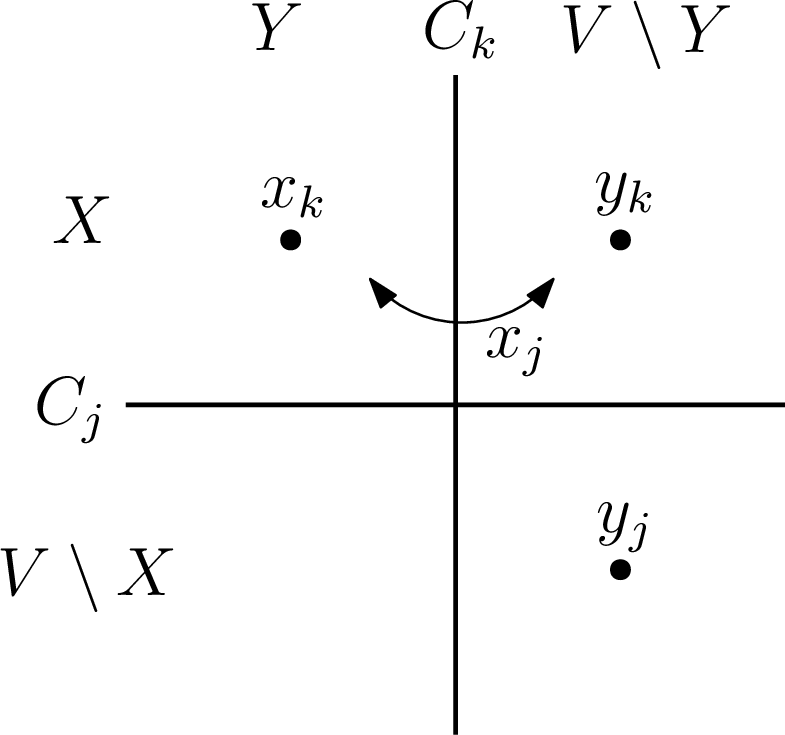}
\end{center}

Now $\delta(X \cup Y)$ separates $x_j$ and $y_j$ so $w(X \cup Y) \ge w(X)$.  Furthermore, $\delta(X \cap Y)$ separates $x_k$ ad $y_k$ so $w(X \cap Y) \ge w(Y)$.  On the other hand, submodularity gives $w(X \cap Y) + w(X \cup Y) \le w(X) + w(Y)$.  It follows from this that $w(X \cap Y) = w(Y)$ and $w(X \cup Y) = w(X)$.  Therefore, $\delta(X \cap Y)$ is a minimum cut separating $x_k$ and $y_k$.  By assumption $C_i$ does not cross $C_j$ and does not cross $C_k$ for $1 \le i \le j-1$, so $C_i$ also does not cross $\delta(X \cap Y)$.  Therefore, after step $j$ of the inner for loop, we have that the updated cut $C_k = \delta(X \cap Y)$ is still a min cut separating $x_k$ and $y_k$ and that $C_k$ does not cross $C_1, \ldots, C_j$, thus proving the claim.  By applying this claim when we finalize the choice of $C_k$ we complete the proof of the (outer) induction.  
\end{proof}

\begin{theorem}
The uncrossed min cut basis algorithm is correct.
\end{theorem}

\begin{proof}
For the graph $G=(V,E)$ and $x,y \in V$, the set of all (incidence vectors of) cuts not separating $x$ and $y$ is a proper subspace of the cocycle space of $G$.  It follows from Lemma \ref{key} that $C_k$ is selected to be a minimum weight cut separating $x_k$ and $y_k$, where none of $C_1, \ldots, C_{k-1}$ separate $x_k$ and $y_k$.  In particular, the minimum weight basis algorithm can be made to select the cuts \(C_1,\ldots,C_{k-1}\) in precisely this order. Therefore, Theorem \ref{mwbac} implies that this algorithm returns a min cut basis, which by Lemma \ref{key} it is uncrossed.
\end{proof}

\section{Uncrossed cuts and trees}

We prove the following theorem which subsumes Lemma \ref{roots} and also establishes the correctness of our final algorithm.  

\begin{theorem}
Let $G = (V,E)$ be a connected weighted graph and let ${\mathcal C} = \{C_1, \ldots, C_{n-1} \}$ be an uncrossed cut basis.  
\begin{enumerate}
\item For every $X \subset V$ with $\delta(X) \in {\mathcal C}$ there is a unique vertex $x \in X$ called the \emph{root of} $X$ for which there does not exist $X' \subset X$ with $x \in X'$ and $\delta(X') \in {\mathcal C}$.

\item For $1 \le i \le n-1$ let $\{X_i, Y_i\}$ be the partition of $V$ with $\delta(X_i) = \delta(Y_i) = C_i$.  Let $x_i$ be the root of $X_i$ and let $y_i$ be the root of $Y_i$.  Then the graph $T = (V, \{ x_1y_1, \ldots, x_{n-1} y_{n-1} \} )$ is a tree.  Moreover, the fundamental partition associated with $x_i y_i, T$ is exactly $\{X_i, Y_i\}$ for $1 \le i \le n-1$.

\item If ${\mathcal C}$ is a min cut basis, the tree constructed in 2 is a Gomory-Hu tree.  In particular, our algorithm producing a Gomory-Hu tree is correct.
\end{enumerate}
\end{theorem}

\begin{proof}
For part 1, let $W = \{X_1, \ldots, X_t\}$ be the collection of all maximal $X_i \subset X$ with the property that $\delta(X_i) \in {\mathcal C}$.  It follows immediately from the assumption that ${\mathcal C}$ is uncrossed that $X_i \cap X_j = \emptyset$ whenever $i \neq j$.  If $\cup_{i=1}^t X_i = X$, then $\delta(X) =  \bigoplus_{i=1}^t \delta(X_i)$ contradicting the assumption that ${\mathcal C}$ is a basis.  If $X \setminus \cup_{i=1}^t X_i$ has size greater than 1, then the vertices in this set are not separated by any cut in ${\mathcal C}$---another contradiction.  It follows that we have $\{x \} = X \setminus \cup_{i=1}^t X_i$ for a vertex $x$, and this is the root of $X$.

For part 2, it follows from the definition of roots that $C_k$ is the unique cut in ${\mathcal C}$ separating $x_k$ and $y_k$.  This immediately implies that the graph $T$ is acyclic, and therefore a tree.  Furthermore, the fundamental partition associated with $x_i y_i, T$ is exactly $\{X_i, Y_i\}$ as claimed.

To prove part 3 we will show that every min cut basis ${\mathcal C}$ contains a minimum weight cut separating any pair of vertices.  To see this, let $D$ be a minimum cut separating $x$ and $y$, and (using the fact that ${\mathcal C}$ is a cut basis) choose ${\mathcal C'} \subseteq {\mathcal C}$ so that $\oplus_{C \in {\mathcal C}' } C = D$.  Since $D$ separates $x$ and $y$, there must exist $C \in {\mathcal C'}$ so that $C$ separates $x$ and $y$.  Now the set $({\mathcal C} \setminus \{C\}) \cup \{D\}$ is a basis, so the minimality of ${\mathcal C}$ implies $w(C) \le w(D)$ giving the desired conclusion.
\end{proof}

\begin{proof}[Proof of Theorem \ref{ghmceq}]
Part 3 of the above lemma immediately implies that 2 implies 1.  For the other direction we have a Gomory-Hu tree $T = (V, \{x_1y_1, \ldots, x_{n-1} y_{n-1} \} )$.  For $1 \le i \le n-1$ we let $\{X_i, V \setminus X_i\}$ be the fundamental partition associated with $x_iy_i, T$ and we let $C_i = \delta(X_i)$.  It is immediate that ${\mathcal C} = \{C_1, \ldots, C_{n-1}\}$ is uncrossed.  Since every $x_i y_i$ is contained in $C_j$ only if $i=j$ we have that ${\mathcal C}$ is a cut basis.  Furthermore, we may select the cuts using the minimum weight basis algorithm in order $C_1, \ldots, C_{n-1}$ by taking the subspace $W$ on step $i$ to be the subspace of all cuts not separating $x_i$ and $y_i$.  Therefore, ${\mathcal C}$ is an uncrossed min cut basis.
\end{proof}

\section{Proof of the Theorem}

In this section we give an independent and non-algorithmic proof of the Gomory-Hu Theorem.  

\begin{proof}[Proof of Theorem \ref{gomory-hu}]
Choose a minimum cut basis ${\mathcal B}$ and a subset ${\mathcal B'} = \{C_1, \ldots, C_k\} \subseteq {\mathcal B}$ so that ${\mathcal B}'$ is uncrossed and subject to this $| {\mathcal B}'|$ is maximum.  If ${\mathcal B'} = {\mathcal B}$ we are done, so we may assume (for a contradiction) this is not true and choose $D \in {\mathcal B} \setminus {\mathcal B'}$.  Let $1 \le i \le k$ and suppose that $C_i$ and $D$ cross.  We may assume that $\{ U_1, U_2, U_3, U_4 \}$ is a partition of $V(G)$ with the property that $\delta(U_1 \cup U_2) = C_i$ and $\delta(U_1 \cup U_3) = D$.  

\begin{center}
\includegraphics[height=3cm]{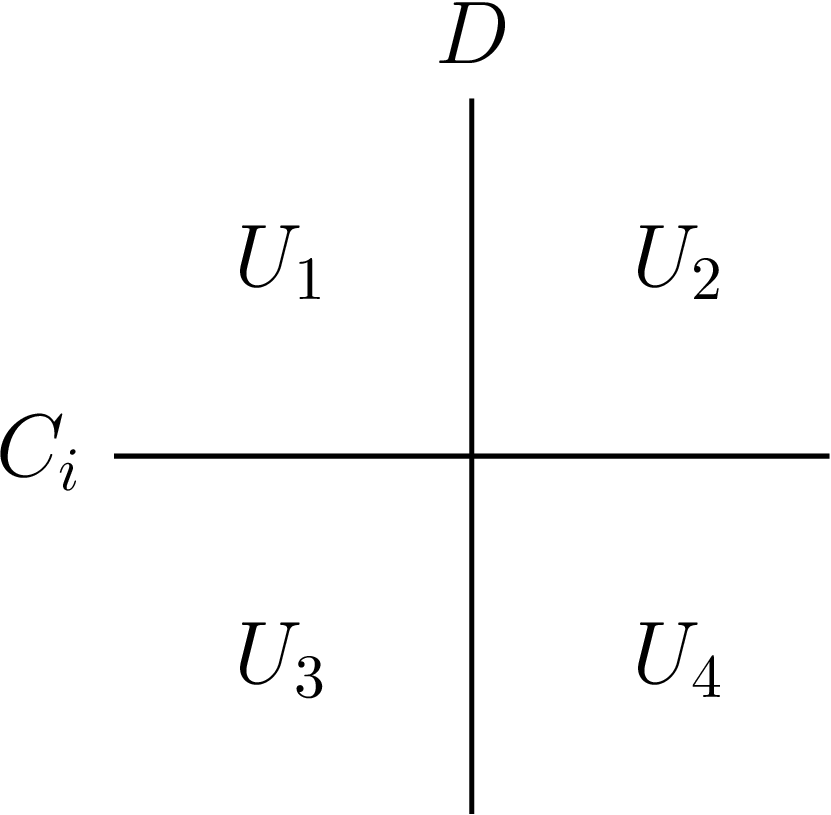}
\end{center}

We claim that the assumption that ${\mathcal B}$ is a cut basis implies that there is exactly one $j \in \{1,2,3,4\}$ for which $\delta(U_j)$ is spanned by ${\mathcal B} \setminus \{ C_i, D \}$.  If this were to hold for distinct indices $j, j'$ then both $\{ C_i, D\}$ and ${\mathcal B} \setminus \{ C_i, D \}$ would span $\delta(U_j) \oplus \delta(U_{j'})$ which is contradictory.  On the other hand, ${\mathcal B}$ does span $\delta(U_1)$, so there must exist a subset of ${\mathcal B} \setminus \{C_i, D\}$ that sums to one of $\delta(U_1)$, $\delta(U_1) \oplus C_i$, $\delta(U_1) \oplus D$, or  $\delta(U_1)  \oplus C_i \oplus D$.  But these four sets are just $\delta(U_1), \delta(U_2), \delta(U_3), \delta(U_4)$ (possibly in a different order).  We may now assume without loss of generality that ${\mathcal B} \setminus \{ C_i, D \}$ spans $U_2$.  This implies that the following sets are also cut bases:
\[ {\mathcal B}^{*} = ({\mathcal B} \setminus \{C_i\}) \cup \{ \delta(U_1) \} \qquad  {\mathcal B}^{**} = ({\mathcal B} \setminus \{D\}) \cup \{ \delta(U_4) \} \]
Since ${\mathcal B}$ is a minimum cut basis, this implies that $w(U_1) \ge w(C_i)$ and $w( U_1 \cup U_2 \cup U_3) = w( U_4 ) \ge w(D)$.  However, our submodularity  inequality gives 
\[  w( U_1 ) + w( U_1 \cup U_2 \cup U_3) \le w (U_1 \cup U_2 ) + w( U_1 \cup U_3) = w(C_i) + w(D) \]
It follows that we must have $w(U_1) = w(C_i)$ and $w( U_4) = w(D)$.  Now we replace $D$ by $\delta(U_4)$ giving us the new min cut basis, which is ${\mathcal B^{**}}$.  If $1 \le i' \le k$ with $i \neq i'$ and $C_{i'}$ is a cut not crossing $D$ before this operation, then $C_{i'}$ and $D$ also do not cross afterward.  It follows that we may repeat this uncrossing operation until $D$ does not cross any of the cuts $C_1, \ldots, C_k$ but then the resulting basis will have an uncrossed subset ${\mathcal B}' \cup \{ D\}$ giving us a contradiction.
\end{proof}

\bibliographystyle{abbrv}
\bibliography{bib}

\end{document}